\documentclass[journal,12pt,onecolumn,draftclsnofoot]{IEEEtran}

\usepackage{amsmath,amssymb,amsfonts,amsthm,mathtools}

\usepackage{booktabs}

\usepackage{cite}
\usepackage[hidelinks]{hyperref}

\allowdisplaybreaks

\newtheorem{Theorem}{Theorem}
\newtheorem{MainThm}{Main Theorem}

\newtheorem{Proposition}[Theorem]{Proposition}
\newtheorem{Lemma}[Theorem]{Lemma}
\newtheorem{Corollary}[Theorem]{Corollary}
\theoremstyle{definition}
\newtheorem{Definition}[Theorem]{Definition}
\newtheorem{Example}[Theorem]{Example}

\newcommand{\Pcal}{\mathcal P}
\newcommand{\Hcal}{\mathcal H}
\newcommand{\lcm}{\operatorname{lcm}}
\newcommand{\ord}{\operatorname{ord}}

\begin{document}

\title{An Optimality Criterion for\\
Equi-Difference Conflict-Avoiding Codes\\
of Odd Length and Weight Three}

\author{Mengxiao Han, Lidong Wang, Xiuling Shan, and Zihong Tian %
\thanks{M. Han, X. Shan, and Z. Tian are with the School of Mathematical Sciences,
Hebei Normal University, Shijiazhuang 050024, China.}%
\thanks{L. Wang is with the School of Intelligence Policing, China People's
Police University, Langfang 065000, China.}%
\thanks{Corresponding authors: Zihong Tian (tianzh68@163.com) and Lidong Wang
(wanglidong@cppu.edu.cn).}%
\thanks{This work was supported by the Science Research Project of the Hebei Education Department under Grant JCZX2026032, the Natural Science Foundation of Hebei Province under Grant A2025205023, the S\&T Program of Hebei under Grant A2023507001 and NSFC under Grant 12571346. }}

\maketitle\enlargethispage{26pt}

\begin{abstract}
Conflict-avoiding codes schedule asynchronous transmissions without
feedback. A code of length $L$ and weight $w$ guarantees each of up to $w$
simultaneously active users at least one successful transmission in every
$L$ consecutive slots. For odd $L$, multiplication by $2$ induces a
permutation of the nonzero residues modulo $L$, taken up to sign. We
determine the maximum size of weight-3 codes when this permutation has at
most four odd cycles, counting fixed points as cycles of length one. Let
$N$ be the largest divisor of $L$ such that $4$ has odd multiplicative
order modulo every prime divisor of $N$. The maximum size exceeds that of a
maximum equi-difference code by exactly one precisely when $N$ is squarefree
and at least three odd cycles have length greater than one; otherwise the
two maxima coincide. In the former case a single non-equi-difference
codeword suffices. The proof combines an arithmetic classification of the
admissible lengths, matching theory, and $p$-adic valuations. For each fixed
$N$ we derive an unconditional asymptotic formula for the number of
admissible lengths. Under the generalized Riemann hypothesis, the prime
lengths covered by our classification have density about $90.38\%$ among
all primes.
\end{abstract}


\section{Introduction}\label{sec:intro}

Conflict-avoiding codes (CACs) specify when users transmit
on an asynchronous multiple-access channel without feedback \cite{1985Massey,1996CAC}. The length of a code is the period
of the transmission schedule, and the weight of a codeword is the number
of transmission slots assigned to a user in each period. For a fixed
length and weight, a basic design problem is to accommodate as many
users as possible.

For integers $L\ge3$ and $2\le w\le L$, let $\mathbb Z_L$ denote
the ring of integers modulo $L$. A CAC of length $L$ and weight
$w$ is a family of $w$-element subsets of $\mathbb Z_L$, called
codewords, whose sets of nonzero differences are pairwise disjoint.
A codeword is \emph{equi-difference} if it is a translate of
$\{0,g,\ldots,(w-1)g\}$ for some $g\in\mathbb Z_L$.
We denote the maximum size of a CAC of length $L$ and weight $w$
by $M(L,w)$ and the maximum size under the
equi-difference restriction by $M^{\mathrm e}(L,w)$.
The two quantities coincide precisely when an equi-difference
code attains the unrestricted maximum.

For weight three, the values of $M(L,3)$ for even $L$ have been
determined through a series of bounds and constructions
\cite{LevenshteinCAC,hexin2CAC2,hexin2CAC4,hexin2CAC1,2010bound}.
For odd $L$, the elementary packing bound need not be attained.
Moreover, allowing non-equi-difference codewords can increase the
maximum size. We study which odd lengths admit such an increase
and how large it can be.

\subsection{Doubling orbits and the coding problem}

Throughout the remainder of the paper, $w=3$ and $L\ge3$ is odd. Since every
nonzero difference $x$ occurs together with $-x$, we work with the difference-pair classes $[x]=\{x,-x\}$. Following
Fu, Lo, and Shum \cite{tuluncac}, let $G(L)$ be the graph whose
vertices are these classes and whose directed edges are given by
$[x]\mapsto[2x]$. Doubling is a permutation, so $G(L)$ is a
disjoint union of cycles. Let $O(L)$ denote the number of cycles
of odd length, including any fixed point.

An ordinary equi-difference codeword with generator $g$ uses the
two classes $[g]$ and $[2g]$, which form an edge of $G(L)$.
The only exception occurs when $3\mid L$. In this case the
codeword $\{0,L/3,2L/3\}$ uses just the fixed point $[L/3]$.
Let $\xi_L=1$ if $3\mid L$ and $\xi_L=0$ otherwise.
A maximum matching covers every vertex of each even cycle and
leaves one vertex uncovered on each odd cycle. After the fixed
point is covered separately, exactly $O(L)-\xi_L$ classes remain
unused by a maximum equi-difference code.

A non-equi-difference codeword uses three distinct classes.
Although it uses more classes than an ordinary equi-difference
codeword, it may use vertices from three different odd cycles
that would otherwise remain unmatched. The bound of Fu, Lo,
and Shum \cite[Lemma~3]{tuluncac}, stated in \eqref{eq:FLS-gap}
below, limits the gain to $\lfloor (O(L)-\xi_L)/3\rfloor$.
Thus the two maxima coincide whenever there are fewer than
three nonfixed odd cycles. When $O(L)\le4$, the only possible
positive gain is one codeword. The bound alone does not
determine whether this gain is attainable.

Four nonfixed odd cycles mark the first case in which the
counting argument permits two non-equi-difference codewords
to contribute to a gain. With three such cycles, an improving
code must use exactly one non-equi-difference codeword, with
one class on each cycle. With four, two codewords could each
meet two odd cycles and use a third class on a common even
cycle. The parity constraints alone allow this distribution.
The question is whether the six classes can be partitioned
into two triples that are both realized by codewords.

\subsection{Arithmetic background and related work}

A CAC is \emph{tight} if its difference sets together cover all
nonzero residues. Criteria for tight equi-difference CACs and
results on optimal equi-difference codes were developed in
\cite{2007nian,hexin2CAC5,hexin2CAC3}. Ma, Zhao, and Shen
\cite{MZS14} obtained optimal constructions for odd prime
lengths and a recursive product construction from tight
odd-length CACs. Hsia, Li, and Sun \cite{zuixinjieguo} used
cyclotomic numbers to establish further optimality results for
prime lengths. Lo et al.~\cite{2024zhangyijin} studied optimal
CACs in a broader setting that includes both constant and
mixed weights.

For an odd prime $p$, let $\ord_p(4)$ denote the multiplicative
order of $4$ modulo $p$, that is, the least positive integer $k$
for which $4^k\equiv1\pmod p$. Define $N$ to be the largest
divisor of $L$ such that $\ord_p(4)$ is odd for every prime
$p\mid N$. Equivalently, write $L=NQ$, where
\[
 N=\prod_{p^a\parallel L,\,\ord_p(4)\ \mathrm{odd}}p^a,
 \qquad Q=L/N.
\]
Here $p^a\parallel L$ means that $p^a$ divides $L$ but $p^{a+1}$
does not, and the empty product equals $1$. In particular,
$\gcd(N,Q)=1$. For each prime $p\mid Q$, we have
$2\mid\ord_p(4)$. Hence $O(L)=O(N)$, with $O(1)=0$
\cite{tuluncac,nearroots}.

Karthick Babu, Moree, Pasupulati, and Sgobba \cite{nearroots}
expressed $O(L)$ in terms of the orders of $4$ modulo divisors
of $L$ and studied the distribution of $O(L)$ over primes and
odd integers. For primes $p$ such that $O(p)$ is an odd prime,
they combined the optimality result of Hsia, Li, and Sun
\cite{zuixinjieguo} with a density calculation
\cite[Theorem~4]{nearroots}. The optimality result is
unconditional, whereas the density calculation assumes the
generalized Riemann hypothesis (GRH).

The distribution of $O(L)$ tells us how often a given orbit
count occurs. It does not tell us whether the unmatched classes
can be combined into a codeword. For composite lengths, two
questions remain even when $O(L)$
is small. Which prime factorizations of $N$ give rise to at most
four odd cycles? Among these factorizations, which allow the
unused difference-pair classes to be covered in a way that
increases the code size? The second question requires information
about both the locations of the classes on the cycles and the
additive relations among their representatives.

\subsection{Contributions and main result}

The main contributions of this paper are as follows.
\begin{enumerate}
\item Starting from the divisor formula for $O(L)$, we give
necessary and sufficient conditions on the prime factorization
of $N$ for $O(L)\le4$.

\item For any odd length, we bound the number of non-equi-difference
codewords needed for a prescribed gain. For $O(L)\le4$, we
characterize the distributions of deleted vertices
that an improving code with one or two non-equi-difference
codewords must satisfy. We also determine when the remaining
paths admit perfect matchings.

\item We combine the deletion patterns with $p$-adic constraints
on the differences within each codeword. Applying these constraints
one prime at a time rules out a gain whenever $N$ has a repeated
prime factor. In particular, the argument treats the mixed cases
$N=p^2q$, $p^3q$, and $p^2q^2$ for distinct primes $p$ and $q$.

\item We combine these obstructions with direct constructions
and lifts from shorter lengths to determine $M(L,3)$ for every
odd $L$ with $O(L)\le4$. Whenever a gain occurs, an optimal code can be constructed
with exactly one non-equi-difference codeword.

\item Applying the counting results of \cite{nearroots}, we
derive an unconditional asymptotic formula for the number of
admissible lengths associated with each fixed $N$. Under GRH,
we also determine the densities, among all primes, of the prime
lengths in our classification and of those in the classification
for which a gain occurs.
\end{enumerate}

The following theorem shows how the squarefreeness of $N$ and
the number of nonfixed odd cycles together determine the gain.

\begin{MainThm}\label{main-result}
Let $L\ge3$ be odd with $O(L)\le4$. Let $N$ be the product
of the full prime powers $p^a\parallel L$ for which $\ord_p(4)$
is odd, with empty product $1$. Put $\xi_L=1$ if $3\mid L$
and $\xi_L=0$ otherwise. Then
\[
 M(L,3)=M^{\mathrm e}(L,3)+\varepsilon_L,
\]
where
\[
 \varepsilon_L=
 \begin{cases}
 1,&\text{if $N$ is squarefree and } O(L)-\xi_L\ge3,\\
 0,&\text{otherwise},
 \end{cases}
\]
and
\[
 M^{\mathrm e}(L,3)=\frac{L-1-2O(L)}{4}+\xi_L.
\]
\end{MainThm}

Thus the number of nonfixed odd orbits determines whether the
bound permits a gain. When it does, squarefreeness of $N$
determines whether that gain is attainable.

For example, $161=7\cdot23$ and
$5929=7^2\cdot11^2$ each have four odd orbits and no fixed
point. In both cases $N=L$, but only the first value of $N$
is squarefree. Consequently, $M(161,3)=M^{\mathrm e}(161,3)+1=39$ and
$M(5929,3)=M^{\mathrm e}(5929,3)=1480$.
Example~\ref{ex:visible-repair} gives the construction for $161$.
For $5929$, proving optimality requires excluding improvements
with two non-equi-difference codewords as well as with one.

The squarefreeness condition applies to $N$ alone. For example,
let $L=33\cdot5^2=825$. Since $\ord_5(4)=2$, the factor $5^2$
belongs to $Q$, leaving $N=33$. Here $O(L)=4$ and $\xi_L=1$.
The three nonfixed odd orbits allow a gain of one, giving
$
 M(825,3)=M^{\mathrm e}(825,3)+1=206.
$

\medskip
\noindent\textit{Relation to previous results.}
The reduction of Fu, Lo, and Shum \cite[Theorem~5]{tuluncac}
allows us to work at length $N$ when $N>1$. Their
Theorem~7 covers powers of non-Wieferich primes $p$ with
$O(p)=1$, where non-Wieferich means $2^{p-1}\not\equiv1\pmod{p^2}$.
The prime cases $O(p)\in\{3,4\}$ are also known
\cite{MZS14,zuixinjieguo}. We use the prime constructions
to identify which orbits a single codeword can meet.

For two distinct primes dividing $N$, the arithmetic classification
separates the construction problem from the obstruction problem.
When $N=pq$ and a gain is permitted, we construct a triple directly
or lift one from a prime length, without assuming a tight input code.
For $N=p^2q$ with three nonfixed odd orbits, it suffices to exclude
a single triple meeting all three. The argument applies to entire
families, including individual lengths tabulated in
\cite[Appendix~C]{tuluncac}. Section~\ref{sec:comparison}
examines five entries that differ from our values.

For $N=p^3q$ or $p^2q^2$ with $3\nmid L$ and $O(L)=4$,
the main difficulty is to exclude two interacting codewords.
In both possible distributions of their six classes, four classes
come from distinct odd cycles and the other two belong to a
common cycle. The latter two classes have identical valuations
at every prime dividing $L$. This observation lets us treat an
extra pair on an odd cycle and an extra pair on an even cycle
in the same argument.

\medskip
\noindent\textit{Organization of the paper.}
Section~\ref{sec:prelim} develops the matching formulation and
counting bounds for arbitrary odd lengths. Section~\ref{sec:arithmetic}
classifies lengths with at most four odd orbits.
Section~\ref{sec:deletion} identifies the deletion patterns and
derives arithmetic obstructions. Section~\ref{sec:exact} gives
constructions, proves Main Theorem~\ref{main-result}, and compares
the resulting sizes with earlier tables. Section~\ref{sec:counting}
applies known distribution theorems to these lengths.
Section~\ref{sec:outlook} discusses the case of five odd orbits.

\section{Preliminaries and a General Packing Framework}\label{sec:prelim}
We first translate the disjointness condition of Section~\ref{sec:intro} into
a packing problem. We then relate the sizes of the doubling
orbits to the divisors of $L$.

\subsection{Codewords and difference pairs}
For a codeword $\mathcal I\subseteq\mathbb Z_L$, define
\begin{equation}
 d^*(\mathcal I)=\{a-b\pmod L: a,b\in\mathcal I,\ a\ne b\}.
\end{equation}
We write $\mathrm{CAC}(L,3)$ for a conflict-avoiding code of
length $L$ and weight three. A family $\mathcal C$ of
three-element subsets of $\mathbb Z_L$ is such a code if and only if
\begin{equation}
 d^*(\mathcal I)\cap d^*(\mathcal J)=\varnothing
 \quad\text{for all distinct }\mathcal I,\mathcal J\in\mathcal C.
\end{equation}
Translation preserves $d^*(\mathcal I)$. Since distinct codewords
have disjoint nonempty difference sets, translating them independently
cannot identify two of them. We may therefore choose a representative
containing $0$ for each codeword. In particular, an equi-difference
word can be written as $\{0,g,2g\}$.

\begin{Definition}[Difference-pair space]\label{def:pair-space}
Put
 \[
 \Pcal_L=(\mathbb Z_L\setminus\{0\})/\{\pm1\},\qquad [x]=\{x,-x\}.
\]
For a three-subset $\mathcal I\subseteq\mathbb Z_L$, define
\[
 \Delta(\mathcal I)=\{[a-b]:a,b\in\mathcal I,\ a\ne b\}\subseteq\Pcal_L.
\]
\end{Definition}

\begin{Lemma}[Difference-pair trichotomy]\label{lem:pair-trichotomy}
Let $L$ be odd and let $\mathcal I\subseteq\mathbb Z_L$ have size three.
Then $|\Delta(\mathcal I)|\in\{1,2,3\}$.  More precisely,
\begin{enumerate}
\item $|\Delta(\mathcal I)|=1$ if and only if $3\mid L$ and $\mathcal I$ is
a translate of the exceptional equi-difference codeword $\{0,L/3,2L/3\}$;
\item $|\Delta(\mathcal I)|=2$ if and only if $\mathcal I$ is a translate of
a non-exceptional equi-difference codeword $\{0,g,2g\}$;
\item otherwise $|\Delta(\mathcal I)|=3$, and $\mathcal I$ is a
non-equi-difference codeword.
\end{enumerate}
Moreover, $\mathcal C$ is a $\mathrm{CAC}(L,3)$ if and only if the sets
$\Delta(\mathcal I)$, $\mathcal I\in\mathcal C$, are pairwise disjoint.
\end{Lemma}
\begin{IEEEproof}
Translate the triple to $\{0,a,b\}$. Its classes are $[a],[b],[b-a]$.
Since $0,a,b$ are distinct, equality of any two classes forces
$b=-a$, $b=2a$ or $a=2b$ modulo $L$. In each case the triple is a
translate of $\{0,g,2g\}$ for some $g\ne0$. Conversely, such a triple
uses $[g]$ and $[2g]$. These coincide exactly when $3g=0$, in which
case $3\mid L$ and $g=\pm L/3$. If all classes are distinct the
triple is non-equi-difference. Finally, disjointness of the class sets
is equivalent to disjointness of the nonzero difference sets.
\end{IEEEproof}

\subsection{The orbit graph and the associated hypergraph}
\begin{Definition}[Orbit graph]\label{def:orbit-graph}
 Define
\[
 \tau_L:\Pcal_L\longrightarrow\Pcal_L,\qquad \tau_L([x])=[2x].
\]
The graph $G(L)$ is the directed graph of the permutation $\tau_L$.
We call a one-vertex orbit a loop and a two-vertex orbit a
$2$-cycle. Orbit parity refers to the number of vertices.
\end{Definition}

For matching purposes we ignore the orientation of the arcs.
A $2$-cycle contributes one edge, even though either vertex may
serve as the generator. We treat the loop separately.

Let $\Hcal_L$ be the $3$-uniform hypergraph on $\Pcal_L$ in which
three distinct classes form an edge if they have representatives
$x,y,z$ with $x+z\equiv y\pmod L$. The word $\{0,x,y\}$
realizes this edge. By Lemma~\ref{lem:pair-trichotomy}, a code
corresponds to a collection of pairwise disjoint hyperedges,
ordinary edges of $G(L)$, and possibly the loop.

Fu, Lo, and Shum \cite[Sec.~3]{tuluncac} encode all three
types of codewords in one hypergraph. We separate the choice of
three-element edges from the completion by equi-difference words.

\subsection{Matching after fixing the non-equi-difference codewords}
Let $G^\circ(L)$ be the simple undirected graph obtained from
$G(L)$ by ignoring orientations, merging parallel edges, and
removing the loop while retaining its vertex. Write $\nu(H)$
for the maximum matching size of a graph $H$. Let $\mathfrak M_L$
be the set of matchings in $\Hcal_L$, including the empty matching.
For $\mathcal F\in\mathfrak M_L$, let $D(\mathcal F)$ be the union
of its triples and put $R_{\mathcal F}=G^\circ(L)-D(\mathcal F)$.
Let $\eta_L(\mathcal F)=1$ if $3\mid L$ and the fixed point
$[L/3]$ lies outside $D(\mathcal F)$, and zero otherwise.

\begin{Proposition}[Matching formulation]\label{prop:matching}
For every odd $L\ge3$,
\begin{equation}\label{eq:matching}
 M(L,3)=\max_{\mathcal F\in\mathfrak M_L}
 \bigl(|\mathcal F|+\nu(R_{\mathcal F})+\eta_L(\mathcal F)\bigr).
\end{equation}
\end{Proposition}
\begin{IEEEproof}
Fix the triples of a code. Its ordinary equi-difference words
form a matching in $R_{\mathcal F}$, and its exceptional word,
if present, requires an unused fixed point. Conversely, realize
each triple by a codeword and take a maximum matching in
$R_{\mathcal F}$. The fixed point, if it survives, is isolated,
so its exceptional word can be added independently.
Lemma~\ref{lem:pair-trichotomy} ensures disjointness in both
directions. Maximizing over the triples gives \eqref{eq:matching}.
\end{IEEEproof}

\subsection{Counting bounds for a prescribed gain}
We use the notation $M(L,3)$, $M^{\mathrm e}(L,3)$, $O(L)$,
and $\xi_L$ from Section~\ref{sec:intro}. The next two results are due to
Fu, Lo, and Shum \cite{tuluncac}.
\begin{Lemma}\label{1001}
A maximum equi-difference code has size
\[
 M^{\mathrm e}(L,3)=\frac{|\Pcal_L|-O(L)}{2}+\xi_L.
\]
\end{Lemma}

\begin{IEEEproof}
Ordinary matching edges cover $|\Pcal_L|-O(L)$ vertices at
most. Alternating edges on each cycle attain this number.
The loop, when present, supplies one further codeword.
\end{IEEEproof}
\begin{Lemma}[Odd-orbit upper bound]\label{lem:odd-orbit-upper}
For every odd $L\ge3$,
\begin{equation}\label{eq:FLS-gap}
 M^{\mathrm e}(L,3)\le M(L,3)\le
 M^{\mathrm e}(L,3)+\left\lfloor\frac{O(L)-\xi_L}{3}\right\rfloor.
\end{equation}
\end{Lemma}
The counting argument behind \cite[Lemma~3]{tuluncac} also
controls the composition of a code, even when the code is not
optimal. We record the bounds with the gain left as a parameter.

\begin{Lemma}[Code composition at gain $g$]\label{lem:composition}
Let $\mathcal C$ be a $\mathrm{CAC}(L,3)$ of odd length and size $M^{\mathrm e}(L,3)+g$
with $g\ge0$. Write $s$ for the number of exceptional words,
$h$ for the number of non-equi-difference words, and $u$ for
the number of unused difference-pair classes. Then
\begin{align}
 u&=O(L)-2\xi_L-2g+s-h,\label{eq:general-unused}\\
 g&\le h\le O(L)-\xi_L-2g.\label{eq:gain-bound}
\end{align}
\end{Lemma}
\begin{IEEEproof}
Removing the $h$ non-equi-difference words leaves at most
$M^{\mathrm e}(L,3)$ words, so $g\le h$. The code uses
$s+2(|\mathcal C|-s-h)+3h$ classes. Subtracting this number
from $(L-1)/2$ and using Lemma~\ref{1001} yields
\eqref{eq:general-unused}. Since $u\ge0$ and $s\le\xi_L$,
the upper bound follows.
\end{IEEEproof}

Combining the two inequalities in \eqref{eq:gain-bound} gives
$3g\le O(L)-\xi_L$, recovering \eqref{eq:FLS-gap}.
When $3g=O(L)-\xi_L$, every such code has $h=g$, $s=\xi_L$, and $u=0$.
In particular, the code is tight.

\begin{Corollary}[Packing bound]\label{thm:coarse-bound}
For every odd $L\ge3$,
\[
M(L,3)\le
\begin{cases}
 (L-1)/4, & L\equiv1,5,9\pmod{12},\\
 (L-3)/4, & L\equiv7,11\pmod{12},\\
 (L+1)/4, & L\equiv3\pmod{12}.
\end{cases}
\]
\end{Corollary}
\begin{IEEEproof}
If $3\nmid L$, then $s=0$ and every codeword uses at least four nonzero
differences.  If $3\mid L$, at most one codeword uses only two differences
and every other codeword uses at least four.  Taking floors in the three congruence classes gives the stated
bounds.
\end{IEEEproof}

\subsection{Orbit lengths and factor reduction}
We now compute $O(L)$ by grouping classes according to the
additive order of their representatives.

For odd $d>1$ and $\gcd(b,d)=1$, let $\ord_d(b)$ be the
least positive integer $k$ with $b^k\equiv1\pmod d$.
Let $\varphi$ denote Euler's totient function.  We write $e_L$ for the
multiplicative order of $2$ modulo $L$, i.e., the least positive integer
$e$ such that $2^e\equiv1\pmod L$, and $c_L$ for the multiplicative
suborder of $2$ modulo $L$, i.e., the least positive integer $c$ such that
$2^c\equiv\pm1\pmod L$.  If $e_L=\varphi(L)$, then $2$ is a primitive root
modulo $L$.  As noted in \cite{tuluncac}, $c_L=e_L$ when $e_L$ is odd,
whereas for even $e_L$ one has $c_L\in\{e_L/2,e_L\}$.

Write $\langle2\rangle_L$ for the orbit containing $[1]$, and
$a\langle2\rangle_L$ for the orbit containing $[a]$.  Every orbit of $G(L)$
has this form, and $|\langle2\rangle_L|=c_L$.

We will use the following two orbit lemmas from \cite{tuluncac}.
\begin{Lemma}\label{1002}
If $[a]\in\Pcal_L$ and $\gcd(a,L)=d$, then the doubling cycle $a\langle2\rangle_L$ is
isomorphic to the standard cycle $\langle2\rangle_{L/d}$.  In particular,
$
 |a\langle2\rangle_L|=c_{L/d}.
$
\end{Lemma}
\begin{Lemma}\label{1003}
Let $L\ge3$ be odd.
\begin{enumerate}
\item The length of every cycle in $G(L)$ divides the length $c_L$ of
$\langle2\rangle_L$.
\item For every divisor $d>1$ of $L$, $c_d\mid\varphi(d)/2$.
\item The total number of cycles in $G(L)$, including loops, is
$
\sum_{\substack{d\mid L\\ d>1}}\frac{\varphi(d)}{2c_d}.
$
\end{enumerate}
\end{Lemma}

\begin{Example}
All the cycles in $G(27)$ are
\[
 \langle2\rangle_{27}=(1,2,4,8,11,5,10,7,13),\quad
 3\langle2\rangle_{27}=(3,6,12),\quad
 9\langle2\rangle_{27}=(9).
\]
Their lengths are $9$, $3$, and $1$, respectively.
\end{Example}

The proof of Lemma~2 in \cite{tuluncac} also gives the following
stratum decomposition.
\begin{Lemma}\label{1004}
Let $L\ge3$ be odd, and let $x>1$ be a divisor of $L$.
Define
\[
 A_x=\left\{[a]\in\Pcal_L:\gcd(a,L)=\frac{L}{x}\right\}.
\]
Then $|A_x|=\varphi(x)/2$, and $A_x$ is partitioned into
$\varphi(x)/(2c_x)$ cycles, each of length $c_x$.
\end{Lemma}

Selecting the odd-length strata in Lemma~\ref{1004} gives the divisor
formula of Fu, Lo, and Shum \cite[Theorem~1]{tuluncac}.
\begin{Theorem}[Odd-orbit divisor formula]\label{cor:exact-O}
For every odd $L\ge3$,\begin{equation}\label{eq:exact-O}
 O(L)=\sum_{d\mid L,\,d>1,\,c_d\text{ odd}}
       \frac{\varphi(d)}{2c_d}.
\end{equation}
\end{Theorem}

To compare \eqref{eq:exact-O} with \cite[Proposition~2]{nearroots},
put $q_d=\ord_d(4)$ for odd $d>1$. Since $q_d\mid c_d$ and $c_d\mid 2q_d$, we have
$c_d=q_d$ if $2^{q_d}\equiv\pm1\pmod d$
and $c_d=2q_d$ otherwise.
Thus a divisor contributes exactly when $q_d$ is odd and
$2^{q_d}\equiv\pm1\pmod d$. For an odd prime $p$,
the only square roots of unity are $\pm1$, so $c_p=q_p$.
For composite $d$ the sign condition matters: $q_{21}=3$ but
$2^3=8\not\equiv\pm1\pmod{21}$, giving $c_{21}=6$.

For a prime $p$, every cycle in $A_p$ has length
$c_p\mid(p-1)/2$.  Recall that $p$ is a \emph{Wieferich prime} (to base
$2$) if $2^{p-1}\equiv1\pmod{p^2}$.  Prime powers behave differently in
the Wieferich case; for example, \cite{tuluncac} records
$O(1093)=0$, $O(3511)=1$, and $O(3511^2)=3512$.

For non-Wieferich primes we use the standard lifting formula
\cite{tuluncac}.
\begin{Lemma}\label{1005}
If $p$ is an odd non-Wieferich prime and $r\ge2$, then
$
e_{p^r}=p^{r-1}e_p,~~ c_{p^r}=p^{r-1}c_p.
$
\end{Lemma}

Because $G(L)$ is a disjoint union of cycles on $(L-1)/2$ vertices, we have
\begin{equation}\label{eq:parity-O}
 O(L)\equiv \frac{L-1}{2}\pmod 2.
\end{equation}
When $L\equiv9\pmod{12}$, the fixed point contributes one odd
orbit. Parity then forces at least one more.

\begin{Corollary}[Invariance of the gain]\label{cor:gain-reduction}
Let $L=NQ$ as in Section~\ref{sec:intro}. For $N>1$,
\begin{equation}\label{eq:reduced-gain}
 M(L,3)-M^{\mathrm e}(L,3)=M(N,3)-M^{\mathrm e}(N,3).
\end{equation}
For $N=1$ the gain is zero.
\end{Corollary}
\begin{IEEEproof}
For $N>1$, Fu, Lo, and Shum \cite[Theorem~5]{tuluncac}
give $O(L)=O(N)$ and $M(L,3)=M(N,3)+(L-N)/4$.
Since $\ord_3(4)=1$, we have $\xi_L=\xi_N$.
Lemma~\ref{1001} gives the same increment $(L-N)/4$ for
the equi-difference maximum. Subtraction proves the claim.
If $N=1$, each divisor $d>1$ of $L$ contains a prime $p$
with even $c_p$. As $c_p\mid c_d$, \eqref{eq:exact-O} gives
$O(L)=0$, and \eqref{eq:FLS-gap} applies.
\end{IEEEproof}

\section{Arithmetic Classification of Odd Doubling Orbits}\label{sec:arithmetic}
We now determine when the sum in \eqref{eq:exact-O} is at most
four. The example $d=21$ in Section~\ref{sec:prelim} shows why the parity of
$\ord_d(4)$ alone does not suffice. For a product of prime
powers, the local signs must also agree.
For an odd prime $p$, write
$(2)_p=\langle2\rangle\le\mathbb Z_p^\times$
for the multiplicative subgroup generated by $2$.
Following \cite{tuluncac}, partition the odd primes into the three classes
\[
\begin{aligned}
T_1&=\{p:c_p\text{ is odd and }-1\notin(2)_p\},\\
T_2&=\{p:c_p\text{ is odd and }-1\in(2)_p\},\\
T_3&=\{p:c_p\text{ is even}\}.
\end{aligned}
\]
For $p\in T_1$ we have $2^{c_p}\equiv1\pmod p$, whereas
for $p\in T_2$ we have $2^{c_p}\equiv-1\pmod p$.
Primes congruent to
$7$, $3$, and $5$ modulo $8$ lie in $T_1$, $T_2$, and $T_3$,
respectively, whereas a prime congruent to $1$ modulo $8$ may belong to any
of the three classes.

\begin{Lemma}\label{1018}
If an odd integer $d>1$ has a prime divisor in $T_3$, then $c_d$ is even.
\end{Lemma}
\begin{IEEEproof}
If $p\mid d$, every congruence $2^k\equiv\pm1\pmod d$ also holds modulo $p$,
so $c_p\mid c_d$.  For $p\in T_3$, $c_p$ is even.
\end{IEEEproof}

For $p\in T_1\cup T_2$, put
$
 \omega(p)=\frac{p-1}{2c_p}.
$
Since $c_p=\ord_p(4)$ for every odd prime $p$, the factorization
$L=NQ$ from Section~\ref{sec:intro} takes the form
\[
 N=\prod_{p^a\parallel L,\,p\in T_1\cup T_2}p^a,
 \qquad Q=\prod_{p^a\parallel L,\,p\in T_3}p^a.
\]
By Lemma~\ref{1018}, only divisors of $N$ can contribute to
\eqref{eq:exact-O}. Thus $N$ is the divisor denoted by $m$ in
\cite[Lemma~3]{nearroots}.
For $p,q\in T_1\cup T_2$, write $p\sim q$ if they lie in the
same class and $p\not\sim q$ otherwise. We recall the relevant
case of the composite suborder analysis of \cite{hexin2CAC3}
and give the proof to make the sign condition explicit.

\begin{Lemma}[Mixed suborders]\label{1009}
Let $p,q\in T_1\cup T_2$ be distinct primes, and let $a,b\ge1$.
Assume that $p$ is non-Wieferich when $a\ge2$ and that $q$ is
non-Wieferich when $b\ge2$.
Put $C=\lcm(c_{p^a},c_{q^b})$. Then
$c_{p^a q^b}=C$ if $p\sim q$ and $c_{p^a q^b}=2C$ otherwise.
In particular, if $pq\mid d\mid L$ and $p\not\sim q$, then
$c_{pq}=2\lcm(c_p,c_q)$ divides $c_d$, so $A_d$ contains only even
orbits. This consequence uses just $a=b=1$.
\end{Lemma}
\begin{IEEEproof}
By Lemma~\ref{1005}, $c_{p^a}=p^{a-1}c_p$ and
$c_{q^b}=q^{b-1}c_q$ whenever a prime is repeated, so both suborders are
odd.  If $p\in T_1$, then $e_p=c_p$, and Lemma~\ref{1005} gives
$e_{p^a}=c_{p^a}$; hence $2^{c_{p^a}}\equiv1\pmod{p^a}$.  If
$p\in T_2$, then $e_p=2c_p$, so $e_{p^a}=2c_{p^a}$ and therefore
$2^{c_{p^a}}\equiv-1\pmod{p^a}$. The same argument applies to $q^b$.  Since $C/c_{p^a}$ and
$C/c_{q^b}$ are odd, raising to the exponent $C$ preserves these two signs.
If $p\sim q$, the signs agree, so $2^C\equiv\pm1\pmod{p^a q^b}$ and
$c_{p^a q^b}=C$.  If $p\not\sim q$, the two signs are opposite, so $C$
is not an admissible suborder exponent, whereas $2^{2C}\equiv1$ modulo
both prime powers.  Any admissible exponent is a multiple of both component
suborders and hence of $C$; therefore the least one is $2C$.
\end{IEEEproof}

\begin{Lemma}[Prime-power and mixed-prime contributions]
\label{lem:active-contributions}
Let $p,q\in T_1\cup T_2$ be distinct primes.
\begin{enumerate}
\item If $p$ is non-Wieferich, then for every $a\ge1$ with $p^a\mid L$,
$A_{p^a}$ contributes exactly $\omega(p)$ odd orbits.
\item If $p$ is Wieferich and $p^2\mid L$, then $A_{p^2}$ alone contributes
$p\omega(p)>4$ odd orbits.
\item Divisors containing a prime from $T_3$ contribute no odd orbit; hence
$O(L)=O(N)$.
\item If $p\not\sim q$,
then every stratum whose index is
divisible by both $p$ and $q$ consists of even orbits.
\item If $p\sim q$ and $pq\mid L$, $A_{pq}$ contributes
\begin{equation}\label{eq:mixed-contribution}
 \frac{\varphi(pq)}{2c_{pq}}
 =2\omega(p)\omega(q)\gcd(c_p,c_q)
\end{equation}
odd orbits.
\end{enumerate}
\end{Lemma}
\begin{IEEEproof}
For (1), Lemma~\ref{1005} gives
$c_{p^a}=p^{a-1}c_p$, so Lemma~\ref{1004} gives
$
 \frac{\varphi(p^a)}{2c_{p^a}}
 =\frac{p-1}{2c_p}=\omega(p).
$
For (2), put $e=e_p$ and $m=(p-1)/e$.  Since $e\mid p-1$ and
$p\nmid m$, write $2^e=1+kp$.  The Wieferich congruence gives
$(1+kp)^m\equiv1\pmod{p^2}$, hence $mk\equiv0\pmod p$ and therefore
$p\mid k$.  Thus $2^e\equiv1\pmod{p^2}$.  Since reduction modulo $p$ gives
$e_p\mid e_{p^2}$, it follows that $e_{p^2}=e_p$.  If $c_p=e_p/2$, then $2^{c_p}$ is a square root of $1$ modulo $p^2$ and
is congruent to $-1$ modulo $p$; since the only square roots of $1$ modulo
$p^2$ are $\pm1$, it follows that $2^{c_p}\equiv-1\pmod{p^2}$.  If
$c_p=e_p$, an exponent giving $\pm1$ modulo $p^2$ would also give
$\pm1$ modulo $p$, so no exponent smaller than $c_p$ is possible.  Hence in
both cases $c_{p^2}=c_p$.  Therefore $A_{p^2}$ contributes
$p(p-1)/(2c_p)=p\omega(p)$ odd orbits.  Here $p\ne3$ because $3$ is not
Wieferich, and $p\ne5$ because $5\in T_3$, so $p\omega(p)>4$.
Part~(3) follows from Lemma~\ref{1018}. For (4), apply
Lemma~\ref{1009} to $pq$ and use $c_{pq}\mid c_d$ for $pq\mid d$.
For (5), the index $pq$ of the stratum is squarefree regardless of
the exponents in $L$. When $p\sim q$, Lemma~\ref{1009} gives
$c_{pq}=\lcm(c_p,c_q)$, from which \eqref{eq:mixed-contribution}
follows.
\end{IEEEproof}

For $p\in T_1\cup T_2$, the possible contributions up to four
can be recognized directly from $c_p$:

\[
\begin{aligned}
\omega(p)=1 &\iff p\equiv3,7\pmod8,\quad c_p=(p-1)/2,\\
\omega(p)=3 &\iff p\equiv3,7\pmod8,\quad c_p=(p-1)/6,\\
\omega(p)=4 &\iff p\equiv1\pmod8,\quad c_p=(p-1)/8.
\end{aligned}
\]
For primes $p$ and $q$ satisfying
$\omega(p)=\omega(q)=1$, the relation $p\sim q$
means that $p$ and $q$ are both
congruent to $3$ modulo $8$ or both congruent to $7$ modulo $8$;
$p\not\sim q$ means that their residues are $3$ and $7$ modulo $8$ in
some order.  Hence the classification below may be read either in the compact
$\omega$-notation or directly in terms of congruence classes, multiplicative
suborders, and prime exponents.

\begin{Theorem}[Classification for $O(L)\le4$]
\label{thm:unified-small-defect}
For an odd integer $L\ge3$, form $N$ as in Section~\ref{sec:intro}.
Then $O(L)\le4$ if and only if $N$ satisfies one of the rows of
Table~\ref{tab:unified-classification} and every prime $l$ with
$l^2\mid N$ is non-Wieferich to base~$2$. The symbols $p,q$
in the table denote distinct primes in
$T_1\cup T_2$. No Wieferich restriction applies to $Q$.
\end{Theorem}

\begin{table}[!t]
\caption{All possibilities for $O(L)\le4$}
\label{tab:unified-classification}
\centering
\setlength{\tabcolsep}{3pt}\footnotesize
\begin{tabular*}{\textwidth}{@{\extracolsep{\fill}}c l l l@{}}
\toprule
$O(L)$ & $N$ & Prime contributions & Additional conditions\\
\midrule
$0$ & $1$ & --- & ---\\
$r$ & $p^r$, $1\le r\le4$ & $\omega(p)=1$ & ---\\
$k$ & $p$ & $\omega(p)=k\in\{3,4\}$ & ---\\
$r+s$ & $p^rq^s$, $r,s\ge1$, $r+s\le4$ &
$\omega(p)=\omega(q)=1$ & $p\not\sim q$\\
$4$ & $pq$ & $\{\omega(p),\omega(q)\}=\{1,3\}$ & $p\not\sim q$\\
$4$ & $pq$ & $\omega(p)=\omega(q)=1$ & $p\sim q$, $\gcd(c_p,c_q)=1$\\
\bottomrule
\end{tabular*}

\par\smallskip\footnotesize All rows require every prime $l$ with
$l^2\mid N$ to be non-Wieferich. This restriction does not apply to $Q$.
\end{table}

\begin{IEEEproof}
Lemma~\ref{lem:active-contributions}(2)--(3) shows that $O(L)=O(N)$ and
that every prime occurring more than once in $N$ when $O(L)\le4$ is non-Wieferich.
If $N$ had three distinct prime divisors, two of them would belong to the
same class, $T_1$ or $T_2$.  The three prime strata contribute at least three odd orbits and
the corresponding mixed stratum contributes at least two by
\eqref{eq:mixed-contribution}; hence $O(L)\ge5$.  Thus $N$ has at most two
distinct prime divisors.

If $N=p^r$, then $O(L)=r\omega(p)$.  Since $c_p$ is odd, $\omega(p)$ is odd
for $p\equiv3,7\pmod8$ and is divisible by four when
$p\equiv1\pmod8$ and $p\in T_1\cup T_2$; primes $p\equiv5\pmod8$ lie in $T_3$.  Hence
$\omega(p)\le4$ implies $\omega(p)\in\{1,3,4\}$, which gives the one-prime rows of the table.

Now let $N=p^{r}q^{s}$.  If $p\sim q$, then $A_{pq}$ already contributes at
least two odd orbits.  If $r+s\ge3$, the pure prime-power strata contribute
at least three more, so $O(L)\ge5$.  Thus $r=s=1$, and
\[
 O(L)=\omega(p)+\omega(q)
 +2\omega(p)\omega(q)\gcd(c_p,c_q).
\]
The two pure strata and the mixed stratum contribute at least one, one, and two orbits, respectively. Equality requires
$\omega(p)=\omega(q)=1$ and $\gcd(c_p,c_q)=1$. These conditions give $O(L)=4$.
If $p\not\sim q$, all mixed strata are even and
$O(L)=r\omega(p)+s\omega(q)$.  If both prime contributions are one, the
condition $O(L)\le4$ gives the exponent patterns $(1,1)$, $(2,1)$,
$(3,1)$, and $(2,2)$, up to interchanging the primes.  If one contribution
is larger than one, the only possibility is
$\{\omega(p),\omega(q)\}=\{3,1\}$ with $r=s=1$.  These are precisely the remaining rows of
Table~\ref{tab:unified-classification}.
Conversely, under the stated non-Wieferich condition, each pure stratum
$A_{p^i}$ contributes $\omega(p)$ odd orbits, including $i=1$ even
when $p$ is Wieferich. Opposite-class mixed strata contribute zero.
The only same-class two-prime row adds two orbits by \eqref{eq:mixed-contribution}.
Adding these contributions gives the indicated count in every row,
including zero for $N=1$.
\end{IEEEproof}

In particular, any two-prime $N$ in the table with a repeated
prime factor has $p\not\sim q$ and $\omega(p)=\omega(q)=1$.
Each pure prime-power stratum then contains exactly one odd
orbit, a fact we will use to distinguish orbits by their valuations.

\section{Deletion Patterns and Arithmetic Obstructions}\label{sec:deletion}
For $O(L)\le4$, call a code \emph{improving} if it has
$M^{\mathrm e}(L,3)+1$ words. By \eqref{eq:gain-bound}, a
gain requires at least three nonfixed odd cycles. Specializing
\eqref{eq:general-unused} and \eqref{eq:gain-bound} to $g=1$ gives
\begin{equation}\label{eq:unused}
 u=O(L)-2\xi_L-2+s-h,\quad 1\le h\le O(L)-\xi_L-2.
\end{equation}
Thus $h=2$ is possible only if $O(L)=4$ and $3\nmid L$.
We first determine how the deleted vertices must be distributed
to leave a matching of the required size in \eqref{eq:matching}.
We then test whether these vertices can form the requisite triples.

\subsection{Deleting vertices from doubling cycles}
Each hyperedge removes three vertices from the graph available
for matching. On any cycle from which vertices are removed,
the positions of the deletions determine whether a perfect
matching remains.

\begin{Lemma}[Matching after deleting vertices]\label{lem:cycle-deletion}
Let $\varnothing\ne S\subseteq V(C)$ for a cycle $C$. Measure each
gap by following the doubling direction from one deleted vertex to
the next, counting edges. For $|S|=1$ the gap is $|V(C)|$.
Then $C-S$ has a perfect matching if and only if every gap is odd.
The empty graph admits the empty matching.
\end{Lemma}
\begin{IEEEproof}
Deleting $S$ leaves paths.  Each path has a perfect matching exactly when it
has an even number of vertices, which is equivalent to the stated distance
condition.
\end{IEEEproof}

To lift a construction, we must preserve both the additive
relation defining a hyperedge and the gaps between deletions.
The next lemma records these properties for any divisor $D>1$
of $L$.
\begin{Lemma}[Scaling and lifting]\label{lem:repair-scaling}
If $L=RD$ with $D>1$, then every edge $\{[x],[y],[z]\}$ of $\Hcal_D$ lifts to the
edge $\{[Rx],[Ry],[Rz]\}$ of $\Hcal_L$.  If, in addition,
$\gcd(R,D)=1$ and every prime divisor of $R$ belongs to $T_3$, then the odd
orbits of $G(L)$ are precisely the $R$-multiples of the odd orbits of
$G(D)$.  Any feasible deletion pattern on these odd orbits can therefore be
completed by equi-difference codewords in $G(L)$.
\end{Lemma}
\begin{IEEEproof}
A relation $[z]=[y-x]$ modulo $D$ remains valid after multiplication by
$R$.  Distinct difference-pair classes remain distinct because
$Rx\equiv\pm Ry\pmod{RD}$ implies $x\equiv\pm y\pmod D$.
Moreover, $\gcd(Ra,RD)=R\gcd(a,D)$ and multiplication by $R$
commutes with doubling.
If every prime divisor of $R$ lies in $T_3$, every divisor of $L$ containing a
prime factor from $R$ has even suborder by Lemma~\ref{1018}.  Hence the
remaining odd strata are indexed by divisors of $D$.  For each such stratum,
multiplication by $R$ gives an orbit-preserving bijection from the
corresponding stratum of $G(D)$.  The lifted deletions therefore occupy the
same cyclic positions, while every untouched even cycle has a perfect
matching.
\end{IEEEproof}

\begin{Lemma}[One-codeword deletion criterion]
\label{lem:deletion-patterns}
Let $L$ be an odd length with at most four odd doubling orbits.
\begin{enumerate}
\item If $3\nmid L$ and $O(L)=3$, then
$M(L,3)=M^{\mathrm e}(L,3)+1$ if and only if an edge of $\Hcal_L$ meets all
three odd orbits.
\item If $3\mid L$ and $O(L)=4$, then
$M(L,3)=M^{\mathrm e}(L,3)+1$ if and only if some edge of
$\Hcal_L$ meets all three nonfixed odd orbits.
\item If $3\nmid L$ and $O(L)=4$, a code of size
$M^{\mathrm e}(L,3)+1$ containing exactly one non-equi-difference codeword
exists if and only if an edge of $\Hcal_L$ meets three distinct odd orbits.
\end{enumerate}
\end{Lemma}
\begin{IEEEproof}
Apply \eqref{eq:unused} to an improving code. For the converse
in each case, we construct a packing with the required number of
unused classes.
\par
In (1), $s=0$ gives $u=1-h$, hence $h=1$ and $u=0$. Every odd
cycle must be hit, since an untouched odd cycle leaves a vertex
unmatched. Conversely, deleting one vertex from each odd cycle
leaves even paths and all even cycles intact.
\par
In (2), $u=s-h$ forces $s=h=1$ and $u=0$. The exceptional codeword
covers the fixed point, so the hyperedge must meet the three remaining
odd cycles. Conversely, such an edge avoids the fixed point. Add the
exceptional codeword and match every remaining path and even cycle.
\par
In (3), $h=1$ and $s=0$ give $u=1$. Fewer than three odd cycles hit
would leave at least two untouched odd cycles, which is impossible.
Conversely, three such deletions leave three even paths. Match these
paths and the even cycles perfectly, and take a maximum matching on
the fourth odd cycle. This leaves exactly one unused class. In all
three constructions the stated $s,h,u$ give the required size.
\end{IEEEproof}

There is one additional possibility when $3\nmid L$ and $O(L)=4$: an
improving code may contain two non-equi-difference codewords.  The next lemma
records the only distributions that such a pair can have.  This case is
needed only for the repeated-prime obstruction below.
\begin{Lemma}[Two-codeword deletion patterns]\label{lem:two-deletion-patterns}
Assume $3\nmid L$, $O(L)=4$, and a code of size
$M^{\mathrm e}(L,3)+1$ contains two non-equi-difference codewords.  Their six
difference-pair classes are distributed in exactly one of the following ways:
\begin{enumerate}
\item $(3,1,1,1)$ among the four odd orbits;
\item one difference-pair class in each odd orbit and two difference-pair classes in one even
orbit.
\end{enumerate}
In case~(1), the three deleted vertices in the repeated odd orbit must have
odd directed gaps between consecutive deletions.  In case~(2), the two
deleted vertices in the even orbit must have an odd directed gap.  These are
precisely the conditions of Lemma~\ref{lem:cycle-deletion} on the repeated
orbit.
\end{Lemma}
\begin{IEEEproof}
Here $s=0$ and $h=2$, so \eqref{eq:unused} gives $u=0$.
Every undeleted vertex must therefore be matched.
The two hyperedges delete six difference-pair classes.  Every odd cycle must lose an odd
number of vertices, and every even cycle that is used must lose an even
number, because all residual paths have to be perfectly matched.  Distributing
six deletions subject to these parity conditions gives only
$(3,1,1,1)$ on the four odd cycles, or $(1,1,1,1)$ on them together with two
deletions on one even cycle.  The final distance conditions are exactly
Lemma~\ref{lem:cycle-deletion} applied to the orbit containing more than one
deletion.
\end{IEEEproof}

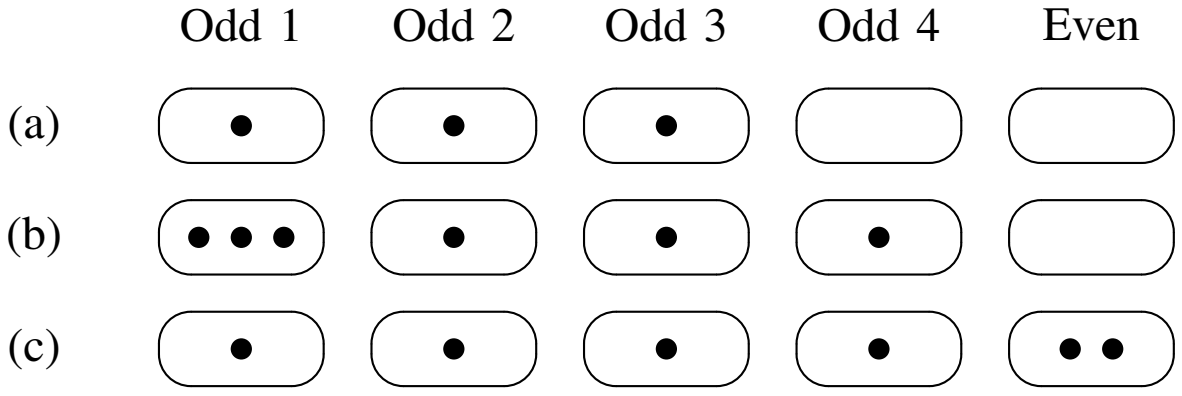
\begin{figure}[!t]
\centering
\setlength{\unitlength}{1pt}
\begin{picture}(228,79)
\footnotesize
\put(48,70){\makebox(0,0){Odd 1}}
\put(88,70){\makebox(0,0){Odd 2}}
\put(128,70){\makebox(0,0){Odd 3}}
\put(168,70){\makebox(0,0){Odd 4}}
\put(208,70){\makebox(0,0){Even}}
\put(9,51){\makebox(0,0){(a)}}
\put(48,51){\oval(31,14)}
\put(48,51){\circle*{4}}
\put(88,51){\oval(31,14)}
\put(88,51){\circle*{4}}
\put(128,51){\oval(31,14)}
\put(128,51){\circle*{4}}
\put(168,51){\oval(31,14)}
\put(208,51){\oval(31,14)}
\put(9,30){\makebox(0,0){(b)}}
\put(48,30){\oval(31,14)}
\put(40,30){\circle*{4}}
\put(48,30){\circle*{4}}
\put(56,30){\circle*{4}}
\put(88,30){\oval(31,14)}
\put(88,30){\circle*{4}}
\put(128,30){\oval(31,14)}
\put(128,30){\circle*{4}}
\put(168,30){\oval(31,14)}
\put(168,30){\circle*{4}}
\put(208,30){\oval(31,14)}
\put(9,9){\makebox(0,0){(c)}}
\put(48,9){\oval(31,14)}
\put(48,9){\circle*{4}}
\put(88,9){\oval(31,14)}
\put(88,9){\circle*{4}}
\put(128,9){\oval(31,14)}
\put(128,9){\circle*{4}}
\put(168,9){\oval(31,14)}
\put(168,9){\circle*{4}}
\put(208,9){\oval(31,14)}
\put(204,9){\circle*{4}}
\put(212,9){\circle*{4}}
\end{picture}
\caption{Deletion counts for a gain of one with four nonfixed
odd orbits. Each oval represents an orbit and each dot a deleted
class. Row (a) uses one hyperedge. Rows (b) and (c) use two.
The last column shows the only even orbit that can be affected.
Dot positions do not specify gaps or membership in a hyperedge.}
\label{fig:deletions}
\end{figure}

Fig.~\ref{fig:deletions} summarizes these counts up to a
permutation of the odd orbits. In rows (b) and (c), removing one
dot from each odd orbit leaves two dots in a single orbit.

\subsection{Valuation obstructions}
A deletion pattern specifies where vertices lie but does not
ensure that they can be grouped into hyperedges.
The three classes of a hyperedge have representatives $x,y,y-x$.
For a prime $p\mid L$, let $v_p$ be the usual $p$-adic valuation.
We truncate it at $v_p(L)$ to make it independent of the choice
of representative.

For $p\mid L$ and $x=[a]\in\Pcal_L$, put
$
 \nu_p(x)=v_p(\gcd(a,L)).
$
Changing $a$ by a multiple of $L$ or replacing it by $-a$ leaves
$\gcd(a,L)$ unchanged.

\begin{Lemma}[Valuation condition]\label{lem:padic-repair}
If $\{[x],[y],[z]\}$ is an edge of $\Hcal_L$, then for every prime $p\mid L$
the minimum of $\nu_p([x]),\nu_p([y]),\nu_p([z])$ is attained at least twice.
\end{Lemma}
\begin{IEEEproof}
Choose representatives with $x+z\equiv y\pmod L$.
If the minimum were attained only once, say at level $j$,
then $j<v_p(L)$. Reducing the relation modulo $p^{j+1}$
would leave exactly one nonzero term, a contradiction.
\end{IEEEproof}

\begin{Corollary}[Simultaneous valuation test]\label{cor:partition}
For any odd $L$ and $h\ge1$, suppose $D\subseteq\Pcal_L$ is
the union of the classes of $h$ non-equi-difference words in
one code. Then $D$ admits a partition into $h$ triples such that,
in each triple and for every $p\mid L$, the minimum of $\nu_p$
occurs at least twice.
\end{Corollary}
\begin{IEEEproof}
Partition the classes according to their codewords and
apply Lemma~\ref{lem:padic-repair} to each triple.
\end{IEEEproof}

The same partition must work at all primes. This is crucial for
$N=p^2q^2$, where the two coordinates impose incompatible triples.
The test is necessary but not sufficient. For instance, modulo $13$ the classes
$[1],[2],[4]$ all have valuation zero, but no signed sum of
$1,2,4$ vanishes modulo $13$, so they do not form an edge.

\begin{Lemma}[Valuation profiles of the odd orbits]\label{lem:valuation-profiles}
Assume $O(L)\le4$ and write $L=NQ$ as in Section~\ref{sec:arithmetic}.
Suppose that $N\in\{p^3,p^2q,p^4,p^3q,p^2q^2\}$,
where $\omega(p)=1$ and, in the two-prime cases,
$p\not\sim q$ with $\omega(q)=1$.  For every stratum $A_d$, every prime $r\mid N$,
and every vertex $x\in A_d$, we have
\begin{equation}\label{eq:stratum-valuation}
 \nu_r(x)=v_r(L/d).
\end{equation}
Consequently, the odd orbits relevant to the repeated-prime cases have the
following valuation profiles:
\[
\begin{array}{c|l}
N & \text{valuation profile}\\ \hline
p^3 & 2,1,0\\
p^2q & (1,1),(0,1),(2,0)\\
p^4 & 3,2,1,0\\
p^3q & (2,1),(1,1),(0,1),(3,0)\\
p^2q^2 & (1,2),(0,2),(2,1),(2,0).
\end{array}
\]
For two-prime rows the coordinates are $(\nu_p,\nu_q)$.
\end{Lemma}
\begin{IEEEproof}
By definition, a vertex in $A_d$ has a representative $a$ with
$\gcd(a,L)=L/d$, proving \eqref{eq:stratum-valuation}. Since
$r\mid N$ implies $r\nmid Q$, the $r$-coordinate is $v_r(N/d)$
for $d\mid N$. By Theorem~\ref{thm:unified-small-defect}, every
repeated prime of $N$ is non-Wieferich. Thus each pure prime-power
stratum contains exactly one odd orbit by the unit contributions.
Mixed strata are even, and the pure strata have distinct valuation
vectors. This is why each displayed vector represents just one
odd orbit. For example,
when $N=p^2q$ the mixed strata are even by Lemma~\ref{1009}, so the three odd
orbits lie in $A_p,A_{p^2},A_q$ and have vectors
$(1,1),(0,1),(2,0)$.  The other rows follow in the same way from the pure
prime-power strata listed by Theorem~\ref{thm:unified-small-defect}.
\end{IEEEproof}

By Lemma~\ref{lem:padic-repair}, a hyperedge cannot
meet three orbit types for which some coordinate has a unique minimum.
\begin{Lemma}[One-codeword repeated-prime obstruction]\label{lem:one-edge-obstruction}
Under the hypotheses of Lemma~\ref{lem:valuation-profiles},
the following assertions hold.
\begin{enumerate}
\item if $N=p^3$ or $N=p^2q$, no edge of $\Hcal_L$ meets all three odd
orbits;
\item if $N=p^4$, $p^3q$, or $p^2q^2$, no edge of $\Hcal_L$ meets three
distinct odd orbits.
\end{enumerate}
\end{Lemma}
\begin{IEEEproof}
For $p^3$ the three valuations are $2,1,0$, so the minimum is unique.  For
$p^2q$, the three vectors $(1,1),(0,1),(2,0)$ have a unique $q$-minimum.
This proves (1) by Lemma~\ref{lem:padic-repair}.

For $p^4$, any three distinct odd-orbit valuations are distinct, so their
minimum is unique.  For $p^3q$, every three-subset containing $(3,0)$ has a
unique $q$-minimum, while the only three-subset not containing $(3,0)$ is
$(2,1),(1,1),(0,1)$ and has a unique $p$-minimum.  For $p^2q^2$, the vector
$(0,2)$ is the only vector with $p$-valuation zero and $(2,0)$ is the only
one with $q$-valuation zero; any three of the four vectors contain at least
one of these two extremes, which is then a unique minimum in its zero
coordinate unless both extremes are present, in which case both coordinates
already have unique minima.  Lemma~\ref{lem:padic-repair} therefore excludes
every such hyperedge.
\end{IEEEproof}

For $O(L)=4$ and $3\nmid L$, it remains to exclude a gain
obtained with two hyperedges.

\begin{Lemma}[Two-codeword repeated-prime obstruction]
\label{prop:nested-core-nonrepair}
Assume $3\nmid L$ and $O(L)=4$.  Suppose that either
$N=p^4$ with $\omega(p)=1$, or
$N\in\{p^3q,p^2q^2\}$ with  $p\not\sim q$ and $\omega(p)=\omega(q)=1$.  Then
$
 M(L,3)=M^{\mathrm e}(L,3).
$
\end{Lemma}
\begin{IEEEproof}
Lemma~\ref{lem:one-edge-obstruction}(2) excludes an improving
code with $h=1$. By \eqref{eq:unused}, only $h=2$ remains.
By Corollary~\ref{cor:partition}, the six classes must admit
a common partition into two triples for all primes.
The six deleted vertices must have one of the two distributions
in Lemma~\ref{lem:two-deletion-patterns}.  All vertices in one doubling orbit
have the same gcd with $L$, hence the same valuation vector, so repeated
vertices from one orbit may be treated as repeated copies of its row in
Lemma~\ref{lem:valuation-profiles}.

First let $N=p^4$ or $p^3q$. Use the $p$-coordinate in the
first case and the $q$-coordinate in the second. Exactly one of the
four odd orbits has value zero in this coordinate. The two additional
vertices have the same valuation vector, whether they come from
an odd or an even orbit. There are therefore either one or three
zeros. A single zero violates Lemma~\ref{lem:padic-repair} in its
triple. With three zeros, all must lie in one triple, since a split
would leave one triple with a unique zero. The other triple then
has distinct $p$-valuations: $1,2,3$ for $p^4$ and $0,1,2$ for
$p^3q$. Again the minimum is unique.
\par
For $N=p^2q^2$, the four odd orbits have a unique zero in each
coordinate, at different vertices. Both additional vertices must
therefore have vector $(0,0)$, ruling out a repeated odd orbit.
In the even-orbit case the three vertices with zero $p$-coordinate
must lie in one triple, as must the three with zero $q$-coordinate.
These sets share the two additional vertices but have distinct
third vertices. They cannot both be triples in a disjoint pair.

Every possible two-codeword distribution therefore violates
Lemma~\ref{lem:padic-repair}.  Hence the one-step improvement is impossible,
and the equi-difference optimum is globally optimal.
\end{IEEEproof}

\section{Optimal Constructions and Proof of the Main Theorem}\label{sec:exact}
\subsection{Constructions meeting three odd orbits}
For squarefree $N$, the cases left open by \eqref{eq:FLS-gap}
require constructions. We first extract a single hyperedge from
the known prime-length constructions. This extra information
matters for index four, where the optimal size alone does not
specify the number of hyperedges.

\begin{Lemma}[Prime case]\label{lem:prime-plus-one}
If $p$ is an odd prime with $c_p$ odd and $\omega(p)\in\{3,4\}$, then
there is an optimal $\mathrm{CAC}(p,3)$ containing exactly one
non-equi-difference codeword.  In particular,
$
 M(p,3)=M^{\mathrm e}(p,3)+1,
$
and the corresponding hyperedge meets three distinct odd
orbits of $G(p)$.
\end{Lemma}
\begin{IEEEproof}
Since $c_p$ is odd, $e_p$ is either $c_p$ or $2c_p$, so $4\nmid e_p$.
Let $\langle-1,2\rangle\le\mathbb Z_p^\times$ denote the subgroup
generated by $-1$ and $2$.  Its order is $2c_p$, and hence
$
 [\mathbb Z_p^\times:\langle-1,2\rangle]=\omega(p).
$
For subgroup index $\omega(p)=3$ or $4$, Proposition~3.2 of
\cite{zuixinjieguo}, together with the coset-triple construction described
there, provides three distinct cosets of $\langle-1,2\rangle$ containing
elements $a,b,c$ with $a+b=c$.  The codeword $\{0,a,c\}$ is therefore
non-equi-difference and uses one difference-pair class from each of those
three cosets. The images of the cosets under the quotient by sign
are the doubling orbits, each of odd size $c_p$. Deleting one class
from each of the three chosen orbits leaves even paths. Match them
perfectly. If $\omega(p)=4$, take a maximum matching on the fourth
orbit, leaving one class unused. This constructs a code with exactly
one non-equi-difference codeword and size $M^{\mathrm e}(p,3)+1$,
which is optimal by \eqref{eq:FLS-gap}. The numerical optimum also
follows from \cite[Corollary~3.3]{zuixinjieguo} and
\cite[Corollary~4.8]{MZS14}.
\end{IEEEproof}

\begin{table}[!t]
\caption{Exact sizes for $O(L)\le4$. A dash indicates an impossible factorization.}
\label{tab:exact}
\centering
\setlength{\tabcolsep}{3pt}\footnotesize
\begin{tabular*}{\textwidth}{@{\extracolsep{\fill}}ccccc@{}}
\toprule
&&&\multicolumn{2}{c}{$M(L,3)$}\\
\cmidrule(l){4-5}
$L\bmod 12$ & $O(L)$ & $M^{\mathrm e}(L,3)$ & $N$ squarefree & $N$ not squarefree\\
\midrule
$3$ & $1$ & $(L+1)/4$ & $(L+1)/4$ & ---\\
$3$ & $3$ & $(L-3)/4$ & --- & $(L-3)/4$\\
$9$ & $2$ & $(L-1)/4$ & $(L-1)/4$ & $(L-1)/4$\\
$9$ & $4$ & $(L-5)/4$ & $(L-1)/4$ & $(L-5)/4$\\
$7,11$ & $1$ & $(L-3)/4$ & $(L-3)/4$ & ---\\
$7,11$ & $3$ & $(L-7)/4$ & $(L-3)/4$ & $(L-7)/4$\\
$1,5$ & $0$ & $(L-1)/4$ & $(L-1)/4$ & ---\\
$1,5$ & $2$ & $(L-5)/4$ & $(L-5)/4$ & $(L-5)/4$\\
$1,5$ & $4$ & $(L-9)/4$ & $(L-5)/4$ & $(L-9)/4$\\
\bottomrule
\end{tabular*}
\end{table}

\begin{Lemma}[Three-orbit constructions]\label{lem:constructible-cores}
Write $L=NQ$ as in Section~\ref{sec:arithmetic}, so every prime divisor of $Q$ lies in
$T_3$.
In the two-prime cases the prime factors of $N$ are distinct.
\begin{enumerate}
\item If $N=p$ and $\omega(p)\in\{3,4\}$, then $\Hcal_L$ contains an edge
meeting three distinct odd orbits.
\item If $N=pq$, $p\not\sim q$, and
$\{\omega(p),\omega(q)\}=\{3,1\}$, then $\Hcal_L$ contains an edge meeting
three distinct odd orbits, all in the pure stratum of the prime with
contribution three.
\item If $N=pq$, $p\sim q$, $\omega(p)=\omega(q)=1$, and
$\gcd(c_p,c_q)=1$, then $\Hcal_L$ contains an edge meeting the unique odd
orbit in each pure prime stratum and one of the two odd orbits in $A_{pq}$.
\item If $N=3p$ with $p\ne3$, $3\sim p$, and $\omega(p)=1$, then $\Hcal_L$ contains an
edge meeting the three nonfixed odd orbits of $G(L)$.
\end{enumerate}
\end{Lemma}
\begin{IEEEproof}
For (1), take the prime-length edge supplied by Lemma~\ref{lem:prime-plus-one}
and lift it through $Q$ using Lemma~\ref{lem:repair-scaling}; here
$\gcd(p,Q)=1$ and every prime divisor of $Q$ lies in $T_3$ by the
definition of the decomposition $L=NQ$.

For (2), suppose without loss of generality that $\omega(p)=3$ and
$\omega(q)=1$.  Scale the prime-length edge for $p$ by $L/p$.  Its vertices
lie in $A_p$ and retain the three distinct $p$-orbits.  These are three odd
orbits; $A_q$ contributes the fourth, while all mixed strata are even by
Lemma~\ref{1009}.  The case with $p$ and $q$ interchanged is identical.

For (3), first work modulo $pq$.  The codeword $\{0,p,q\}$ has pair classes
$[p],[q],[q-p]$.  They lie in $A_q,A_p,A_{pq}$, respectively, because
$\gcd(q-p,pq)=1$.  The two pure strata each consist of one odd orbit, while
\eqref{eq:mixed-contribution} and $\gcd(c_p,c_q)=1$ show that $A_{pq}$
consists of two odd orbits.  Hence the three pair classes meet three distinct
odd orbits.  Lift through $Q$.

For (4), first work modulo $3p$.  Since $3,p\in T_2$ and both have unit
contribution, $A_p$ is one odd orbit and $A_{3p}$ consists of two odd orbits;
$A_3$ is the exceptional fixed point.  Choose one pair class from each of the
two unit orbits in $A_{3p}$.  Each class has a representative congruent to
$1$ modulo $3$ after changing its sign if necessary; call the representatives
$u,v$.  Then $3\mid u-v$.  If $p\mid u-v$ as well, then
$u\equiv v\pmod{3p}$, contradicting the choice of distinct pair classes.
Thus $\gcd(u-v,3p)=3$, so $[u-v]\in A_p$.  The resulting hyperedge meets
exactly the three nonfixed odd orbits, and lifting through $Q$ completes the
construction.
\end{IEEEproof}
When one prime is $3$, the edge in (3) uses the fixed point.
Part (4) supplies a different edge that avoids it, as required by
Lemma~\ref{lem:deletion-patterns}(2).

\begin{table}[!t]
\caption{Odd-orbit representatives and constructions for $L=Nb^s$ (entries before scaling)}
\label{tab:families}
\centering
\setlength{\tabcolsep}{3pt}\footnotesize
\begin{tabular*}{\textwidth}{@{\extracolsep{\fill}}rlcccllc@{}}
\toprule
$N$ & Factorization & $b$ & $O(L)$ & $\varepsilon_L$ & Representatives & $(x,y)$ & $M(N,3)$\\
\midrule
$49$ & $7^2$ & $5$ & $2$ & $0$ & $7,1$ & --- & $11$\\
$77$ & $7\cdot 11$ & $13$ & $2$ & $0$ & $7,11$ & --- & $18$\\
$27$ & $3^3$ & $5$ & $3$ & $0$ & $1,3,9$ & --- & $6$\\
$31$ & $31$ & $5$ & $3$ & $1$ & $1,3,5$ & $(1, 6)$ & $7$\\
$63$ & $3^2\cdot 7$ & $13$ & $3$ & $0$ & $7,9,21$ & --- & $15$\\
$147$ & $3\cdot 7^2$ & $29$ & $3$ & $0$ & $3,21,49$ & --- & $36$\\
$847$ & $7\cdot 11^2$ & $13$ & $3$ & $0$ & $7,77,121$ & --- & $210$\\
$1331$ & $11^3$ & $5$ & $3$ & $0$ & $1,11,121$ & --- & $331$\\
$33$ & $3\cdot 11$ & $5$ & $4$ & $1$ & $11,1,3,5$ & $(1, 6)$ & $8$\\
$73$ & $73$ & $5$ & $4$ & $1$ & $1,3,5,11$ & $(3, 5)$ & $17$\\
$81$ & $3^4$ & $5$ & $4$ & $0$ & $1,3,9,27$ & --- & $19$\\
$93$ & $3\cdot 31$ & $5$ & $4$ & $1$ & $31,3,9,15$ & $(6, 15)$ & $23$\\
$161$ & $7\cdot 23$ & $5$ & $4$ & $1$ & $1,7,23,3$ & $(7, 23)$ & $39$\\
$189$ & $3^3\cdot 7$ & $13$ & $4$ & $0$ & $7,21,27,63$ & --- & $46$\\
$341$ & $11\cdot 31$ & $5$ & $4$ & $1$ & $11,31,33,55$ & $(33, 88)$ & $84$\\
$441$ & $3^2\cdot 7^2$ & $29$ & $4$ & $0$ & $9,49,63,147$ & --- & $109$\\
$1029$ & $3\cdot 7^3$ & $37$ & $4$ & $0$ & $3,21,147,343$ & --- & $256$\\
$2401$ & $7^4$ & $5$ & $4$ & $0$ & $1,7,49,343$ & --- & $598$\\
$3773$ & $7^3\cdot 11$ & $5$ & $4$ & $0$ & $11,77,343,539$ & --- & $941$\\
$5929$ & $7^2\cdot 11^2$ & $29$ & $4$ & $0$ & $49,121,539,847$ & --- & $1480$\\
\bottomrule
\end{tabular*}
\end{table}

\subsection{Proof and exact sizes}
\begin{IEEEproof}[Proof of Main Theorem~\ref{main-result}]
As $|\Pcal_L|=(L-1)/2$, Lemma~\ref{1001} gives the asserted
formula for $M^{\mathrm e}(L,3)$. If $O(L)-\xi_L<3$, then
\eqref{eq:FLS-gap} gives $\varepsilon_L=0$. Otherwise the gain
is at most one. We prove that it equals one exactly when $N$
is squarefree.

\emph{Squarefree $N$.}
If $3\nmid L$, the relevant rows of
Table~\ref{tab:unified-classification} have either $N=p$ with
$\omega(p)\in\{3,4\}$ or $N=pq$ with $O(L)=4$.
Lemma~\ref{lem:constructible-cores}(1)--(3) supplies a hyperedge
meeting three distinct odd orbits. By
Lemma~\ref{lem:deletion-patterns}(1) or (3), this gives a gain
of one.

If $3\mid L$, then $O(L)=4$ and $N=3p$, since $3\in T_2$
and $\omega(3)=1$. The hyperedge must avoid the fixed point.
For $3\not\sim p$, we have $\omega(p)=3$, and
Lemma~\ref{lem:constructible-cores}(2) gives an edge in $A_p$.
For $3\sim p$, we have $\omega(p)=1$ and use part~(4) of the
same lemma. In either case Lemma~\ref{lem:deletion-patterns}(2)
gives $\varepsilon_L=1$.

\emph{Nonsquarefree $N$.}
For $O(L)=3$, the only possibilities are $p^3$ and $p^2q$.
Lemma~\ref{lem:one-edge-obstruction}(1) excludes the hyperedge
required by Lemma~\ref{lem:deletion-patterns}(1).
For $O(L)=4$, the possibilities are $p^4$, $p^3q$, and $p^2q^2$.
If $3\mid L$, Lemma~\ref{lem:one-edge-obstruction}(2) rules out
an edge through the three nonfixed odd orbits, contrary to the
necessary condition in Lemma~\ref{lem:deletion-patterns}(2).
If $3\nmid L$, Lemma~\ref{prop:nested-core-nonrepair}
excludes both one and two hyperedges in an improving code.
Thus $\varepsilon_L=0$ in every nonsquarefree case.
\end{IEEEproof}

\begin{Corollary}\label{cor:one-word}
Under the hypotheses of Main Theorem~\ref{main-result}, if
$\varepsilon_L=1$, the minimum number of non-equi-difference
codewords in an optimal code is one.
\end{Corollary}
\begin{IEEEproof}
An equi-difference code alone cannot attain the larger size.
Each construction in the squarefree case of the proof above
uses one hyperedge. Lemma~\ref{lem:deletion-patterns} completes
it with equi-difference codewords.
\end{IEEEproof}

Table~\ref{tab:exact} gives the resulting sizes. To use it,
first determine $O(L)$ from Table~\ref{tab:unified-classification}.
Equation~\eqref{eq:parity-O} and the fixed point when $3\mid L$
give the nine possible rows. Where both types of $N$ occur, the final two columns differ
exactly when at least three odd orbits are nonfixed.

\subsection{Examples and infinite families}
\begin{Example}[A composite-length improvement]\label{ex:visible-repair}
For $L=161$, the two pure strata $A_7$ and $A_{23}$ each
form a single odd orbit. The two orbits in $A_{161}$ have
representatives $1$ and $3$. The classes $[7]$, $[23]$, and
$[16]$ of $\{0,7,23\}$ meet $A_{23}$, $A_7$, and the orbit of
$[1]$, respectively. Deleting these vertices leaves paths on $10$, $2$, and $32$
vertices, respectively. The untouched $33$-cycle
contributes $16$ matching edges. The total is therefore
$1+5+1+16+16=39$.
\end{Example}

\begin{Example}[An exceptional-orbit improvement]\label{ex:visible-repair-33}
Let $L=N=33=3\cdot11$.  The exceptional fixed point is $[11]$.  The other
three odd orbits are represented by
\[
 \langle2\rangle_{33},\qquad 3\langle2\rangle_{33},\qquad
 5\langle2\rangle_{33}.
\]
The word $\{0,1,6\}$ uses $[1],[6],[5]$, one from each
of these orbits. Include the exceptional word $\{0,11,22\}$ and
complete
the code with $\{0,g,2g\}$ for $g\in\{2,8,12,15,10,7\}$.
These six words cover the pairs of vertices $(2,4)$, $(8,16)$,
$(12,9)$, $(15,3)$, $(10,13)$ and $(7,14)$. Together the eight
words cover all sixteen classes exactly once.
\end{Example}

Table~\ref{tab:families} gives twenty families with $L=Nb^s$
and $s\ge0$. Each listed prime $b$ is congruent to $5$ modulo
$8$, so $Q=b^s$. The representatives and the pair $(x,y)$
refer to length $N$. Multiply the representatives by $Q$ to
obtain those for $L$. When $\varepsilon_L=1$, use the word
$\{0,Qx,Qy\}$ as in Lemma~\ref{lem:repair-scaling}.
In every row include the exceptional word if $3\mid L$ and take
maximum matchings on the remaining graph. For example, the row
$N=33$ with $s=2$ gives $\{0,25,150\}$ at length $825$.
The last column determines the size for all $s$ via
$M(L,3)=M(N,3)+(L-N)/4$ \cite[Theorem~5]{tuluncac}.

\subsection{Comparison with previously tabulated values}\label{sec:comparison}
Five values in our range differ from the entries printed in
Fu, Lo, and Shum \cite[Appendix~C, Tables~3 and~4]{tuluncac} on pp.~308--309.
Table~\ref{tab:fls} compares the two sets of values.
\begin{table}[!htbp]
\caption{Comparison with \cite[Appendix~C]{tuluncac} and valuations of the nonfixed odd orbits}
\label{tab:fls}
\centering
\setlength{\tabcolsep}{3pt}
\begin{tabular*}{\linewidth}{@{\extracolsep{\fill}}rrrrrrccc@{}}
\toprule
$L$ & $N$ & $O(L)$ & $M^{\mathrm e}(L,3)$ & Tabulated & $M(L,3)$ &
Representatives & $p$ & Valuations\\
\midrule
189 & 189 & 4 & 46 & 47 & 46 & $(7,21,27)$ & 7 & $(1,1,0)$\\
343 & 343 & 3 & 84 & 85 & 84 & $(1,7,49)$ & 7 & $(0,1,2)$\\
365 &  73 & 4 & 89 & 89 & 90 & --- & --- & ---\\
405 &  81 & 4 & 100 & 101 & 100 & $(5,15,45)$ & 3 & $(0,1,2)$\\
441 & 441 & 4 & 109 & 110 & 109 & $(9,49,63)$ & 7 & $(0,2,1)$\\
\bottomrule
\end{tabular*}
\end{table}

\begin{samepage}
For $L=189,343,405,441$, any gain requires a single triple meeting
all three nonfixed odd orbits by \eqref{eq:gain-bound} and
Lemma~\ref{lem:deletion-patterns}. The last three columns list one
representative per orbit and its valuation at the indicated prime,
using Lemma~\ref{1004} and
Table~\ref{tab:unified-classification}. Each of these four rows has
a unique minimum, so Lemma~\ref{lem:padic-repair} rules out a gain.
The value for $343=7^3$
also follows from \cite[Theorem~7]{tuluncac}, and the value
for $405=5\cdot3^4$ follows from
\cite[Theorems~5 and~7]{tuluncac}.\par
\end{samepage}

\begin{samepage}
For $L=365=5\cdot73$, the classes $[1],[5],[6]$ lie on distinct
odd orbits modulo $73$. Scaling $\{0,1,6\}$ by $5$ gives $\{0,5,30\}$.
The remaining three eight-vertex paths, one nine-cycle and
$146$ vertices on even cycles give $1+3\cdot4+4+73=90$ words,
optimal by \eqref{eq:FLS-gap}. Equivalently,
\cite[Theorem~5]{tuluncac} gives $M(365,3)=73+M(73,3)=90$.
\par
\end{samepage}

\section{Distribution of Admissible Lengths and Optimality Gains}\label{sec:counting}
We apply the distribution results of Karthick Babu et al.~\cite{nearroots} in two ways. For fixed $N$, we count all lengths
with the same gain. For prime lengths, we compute how often the
orbit bound holds and how often it holds with a positive gain.

Table~\ref{tab:families} varies a single prime power in $Q$.
We now allow every $Q$ whose prime divisors lie in $T_3$.
This counts all lengths with the same $N$ and, by Main
Theorem~\ref{main-result}, the same gain $\varepsilon_L$.

\begin{Corollary}\label{cor:fixed-N}
Fix $N$ as in Table~\ref{tab:unified-classification}, subject to
all the conditions of Theorem~\ref{thm:unified-small-defect}.
Let $F_N(x)$ count odd $L$ with $3\le L\le x$ for which the
divisor in Main Theorem~\ref{main-result} is $N$. For fixed $N$,
\[
 F_N(x)\sim\frac{C_0}{N}\frac{x}{(\log x)^{7/12}}
 \qquad (x\to\infty),
\]
where $C_0$ is the constant in \cite[Theorem~5]{nearroots}.
For every length counted by $F_N(x)$, we have
$\varepsilon_L=\varepsilon_N$ if $N>1$ and $\varepsilon_L=0$
if $N=1$.
\end{Corollary}
\begin{IEEEproof}
Since $O(Q)=0$ exactly when every prime divisor of $Q$ lies
in $T_3$, the admissible $Q>1$ are counted by $N_0(x/N)$
in \cite[Theorem~5]{nearroots}. All are coprime to $N$.
For $x\ge N$, the choice $Q=1$ contributes one further length
exactly when $N>1$. Hence $F_N(x)=N_0(x/N)+\mathbf{1}_{N>1}$.
The asymptotic follows from $\log(x/N)\sim\log x$.
The assertion about the gain follows from Corollary~\ref{cor:gain-reduction}.
\end{IEEEproof}

For instance, the families with $N=161$ and $N=5929$ have
the same orbit count but different gains, as in Section~\ref{sec:intro}.
Their counting functions satisfy
$F_{161}(x)/F_{5929}(x)\to5929/161$.

We next let the length itself run through the primes. Both
densities below are relative to the set of all primes.

\begin{Corollary}[Prime lengths under GRH]\label{cor:density}
Assume GRH as in \cite{nearroots}. Among all primes, the odd
primes $p$ with $O(p)\le4$ have relative natural density
\[
 \frac{5}{12}+\frac{469}{360}A\approx0.903848\quad(90.38\%),
\]
where $A=\prod_{\ell\ {\rm prime}}(1-1/(\ell(\ell-1)))$
is Artin's constant. The subset with $O(p)\le4$
and $M(p,3)>M^{\mathrm e}(p,3)$ has relative natural density
\[
 \frac{109}{360}A\approx0.113226\quad(11.32\%)
\]
among all primes.
\end{Corollary}
\begin{IEEEproof}
Let $\delta_k$ denote the density of primes with $O(p)=k$.
By \cite[Theorems~1 and~2]{nearroots},
\[
 (\delta_0,\delta_1,\delta_2,\delta_3,\delta_4)
 =\left(\frac5{12},A,0,\frac{8A}{45},\frac A8\right).
\]
Indeed, the factor $E(k)$ in \cite[Eq.~(1)]{nearroots}
satisfies $E(3)=8/45$ and $E(4)=3/16$, with the latter
multiplied by $2/3$ in the density formula. Summing the five
densities gives the first claim. For $p>3$, $N$ is either $1$
or $p$, and $\xi_p=0$. Main Theorem~\ref{main-result} therefore
selects exactly $k=3,4$ for a gain in this range. Consequently, the density for a positive gain within the orbit
bound, relative to all primes, is
\[
 \delta_3+\delta_4=\frac{8A}{45}+\frac{A}{8}=\frac{109A}{360}.
\]
\end{IEEEproof}

\medskip
\noindent\emph{Proportion within the classified prime lengths.}
Under the same GRH assumption, restricting the denominator to
primes with $O(p)\le4$ gives the limiting proportion
\[
 \frac{109A/360}{5/12+469A/360}
 =\frac{109A}{150+469A}\approx0.12527.
\]
Thus within this set of primes, approximately $12.53\%$ admit
a gain and $87.47\%$ admit an optimal equi-difference code.

\section{Conclusion}\label{sec:outlook}
For odd lengths with at most four odd doubling orbits, a
maximum equi-difference code can be improved precisely when at
least three odd orbits are nonfixed and $N$ is squarefree.
The first condition comes from counting unused difference
classes. The second follows from the additive constraints
on triples of classes, together with the constructions for
squarefree $N$.

There is a distinction between proving optimality and constructing
an optimal code. With four nonfixed odd orbits, a proof that
excludes a gain must account for two interacting codewords,
even if neither meets three odd orbits. Yet whenever a gain
is attainable in our range, one non-equi-difference codeword
suffices by Corollary~\ref{cor:one-word}. The remaining codewords come from a matching and,
when present, the fixed point.

By Corollary~\ref{cor:gain-reduction}, changing $Q$ while
keeping $N$ fixed preserves the gain. The count of lengths for
each fixed $N$ is unconditional. The proportions among prime
lengths in Corollary~\ref{cor:density} are conditional on GRH.

The matching formulation, the bounds in \eqref{eq:gain-bound},
and the simultaneous valuation test apply to arbitrary odd
lengths. For $O(L)=5$ and $3\nmid L$, a gain is still at most
one, but \eqref{eq:general-unused} now gives $u=3-h$ for a
code attaining that gain. In particular, three disjoint triples
would have to leave a graph with a perfect matching. Does one
triple still suffice whenever a gain is attainable, or does some
length in this range require at least two non-equi-difference
codewords in every optimal code?

\section*{Declaration of Generative AI Use}
During the preparation of this manuscript, the authors used generative
AI to assist in checking calculations and revising the language and
exposition. The authors reviewed and edited the AI-assisted material
and take full responsibility for the content of the manuscript.


\begin{thebibliography}{99}
\raggedright

\bibitem{1985Massey}
J. L. Massey and P. Mathys, ``The collision channel without feedback,''
\emph{IEEE Trans. Inf. Theory}, vol. 31, no. 2, pp. 192--204, Mar. 1985.

\bibitem{1996CAC}
B. S. Tsybakov and J. H. Weber, ``Conflict-avoiding codes,'' in
\emph{Proc. 17th Symp. Inf. Theory Benelux}, Enschede, The Netherlands,
1996, pp. 49--55.

\bibitem{LevenshteinCAC}
V. I. Levenshtein and V. D. Tonchev, ``Optimal conflict-avoiding codes for
three active users,'' in \emph{Proc. IEEE Int. Symp. Inf. Theory (ISIT)},
Adelaide, Australia, 2005, pp. 535--537.

\bibitem{hexin2CAC2}
M. Jimbo, M. Mishima, S. Janiszewski, A. Y. Teymorian, and V. D. Tonchev,
``On conflict-avoiding codes of length $n=4m$ for three active users,''
\emph{IEEE Trans. Inf. Theory}, vol. 53, no. 8, pp. 2732--2742, Aug. 2007.

\bibitem{hexin2CAC4}
M. Mishima, H.-L. Fu, and S. Uruno, ``Optimal conflict-avoiding codes of
length $n\equiv0\pmod{16}$ and weight 3,'' \emph{Des. Codes Cryptogr.},
vol. 52, no. 3, pp. 275--291, Sep. 2009.

\bibitem{hexin2CAC1}
H.-L. Fu, Y.-H. Lin, and M. Mishima, ``Optimal conflict-avoiding codes of
even length and weight 3,'' \emph{IEEE Trans. Inf. Theory}, vol. 56, no. 11,
pp. 5747--5756, Nov. 2010.

\bibitem{2010bound}
K. W. Shum, W. S. Wong, and C. S. Chen, ``A general upper bound on the size
of constant-weight conflict-avoiding codes,'' \emph{IEEE Trans. Inf. Theory},
vol. 56, no. 7, pp. 3265--3276, Jul. 2010.

\bibitem{tuluncac}
H.-L. Fu, Y.-H. Lo, and K. W. Shum, ``Optimal conflict-avoiding codes of odd
length and weight three,'' \emph{Des. Codes Cryptogr.}, vol. 72, no. 2,
pp. 289--309, 2014.

\bibitem{2007nian}
K. Momihara, ``Necessary and sufficient conditions for tight equi-difference
conflict-avoiding codes of weight three,'' \emph{Des. Codes Cryptogr.},
vol. 45, no. 3, pp. 379--390, Dec. 2007.

\bibitem{hexin2CAC5}
S.-L. Wu and H.-L. Fu, ``Optimal tight equi-difference conflict-avoiding codes
of length $n=2^k\pm1$ and weight 3,'' \emph{J. Combin. Des.}, vol. 21,
no. 6, pp. 223--231, Jun. 2013.

\bibitem{hexin2CAC3}
Y. Lin, M. Mishima, J. Satoh, and M. Jimbo, ``Optimal equi-difference
conflict-avoiding codes of odd length and weight three,'' \emph{Finite Fields
Appl.}, vol. 26, pp. 49--68, Mar. 2014.

\bibitem{MZS14}
W. Ma, C.-E. Zhao, and D. Shen, ``New optimal constructions of
conflict-avoiding codes of odd length and weight 3,'' \emph{Des. Codes
Cryptogr.}, vol. 73, no. 3, pp. 791--804, Dec. 2014.

\bibitem{zuixinjieguo}
L.-C. Hsia, H.-C. Li, and W.-L. Sun, ``Conflict-avoiding codes of prime
lengths and cyclotomic numbers,'' \emph{IEEE Trans. Inf. Theory}, vol. 70,
no. 10, pp. 6834--6841, Oct. 2024.

\bibitem{2024zhangyijin}
Y.-H. Lo, T.-L. Wong, K.-K. Xu, and Y.-J. Zhang, ``Optimal constant-weight
and mixed-weight conflict-avoiding codes,'' \emph{IEEE Trans. Inf. Theory},
vol. 71, no. 3, pp. 2257--2270, Mar. 2025.

\bibitem{nearroots}
C.~G. Karthick Babu, P. Moree, S.~K. Pasupulati, and P. Sgobba,
``Conflict-avoiding codes and near-primitive roots,'' arXiv:2610.05914v1,
Oct. 2026.
\end{thebibliography}
\end{document}